\documentclass[jmp,amsmath,amssymb,reprint,onecolumn]{revtex4-1}
\usepackage{mathptmx}
\usepackage[T1]{fontenc}
\usepackage[utf8]{inputenc}
\usepackage{tikz}
\usepackage{amsmath}
\usepackage{amsthm}
\usepackage{graphicx}

\makeatletter

\providecolor{lyxadded}{rgb}{0,0,1}
\providecolor{lyxdeleted}{rgb}{1,0,0}
\usetikzlibrary{calc}
\newcommand{\lyxobjectsout}[1]{%
  \bgroup%
  \color{lyxdeleted}%
  \tikz{
    \node[inner sep=0pt,outer sep=0pt](lyxdelobj){#1};
    \draw($(lyxdelobj.south west)+(2em,.5em)$)--($(lyxdelobj.north east)-(2em,.5em)$);
  }
  \egroup%
}

\DeclareRobustCommand{\lyxdisplayobjdeleted}[4][]{%
  \ifx#4\empty\else%
     \leavevmode\\%
     \lyxobjectsout{\parbox{\linewidth}{#4}}%
  \fi%
}
\DeclareRobustCommand{\lyxudisplayobjdeleted}[4][]{%
  \ifx#4\empty\else%
     \leavevmode\\%
     \raisebox{-\belowdisplayshortskip}{%
                \lyxobjectsout{\parbox[b]{\linewidth}{#4}}}%
     \leavevmode\\%
  \fi%
}

\usepackage{dcolumn}
\usepackage{bm}
\usepackage{etoolbox}

\usepackage{color}
\definecolor{cyan}{rgb}{0, 0.707031, 0.707031}
\definecolor{green}{rgb}{0, 0.707031, 0}
\definecolor{yellow}{rgb}{0.828125, 0.828125, 0}

\usepackage{caption}
\usepackage{subcaption}

\makeatletter
\def\@email#1#2{%
  \endgroup
  \patchcmd{\titleblock@produce}
    {\frontmatter@RRAPformat}
    {\frontmatter@RRAPformat
      {\produce@RRAP{*#1\href{mailto:#2}{#2}}}%
     \frontmatter@RRAPformat}
    {}{}
}%
\makeatother

\theoremstyle{plain}
\newtheorem{thm}{\protect\theoremname}\newtheorem{prop}{\protect\propositionname}\providecommand{\theoremname}{Theorem}
\providecommand{\propositionname}{Proposition}
\providecommand{\conjecturename}{Conjecture}

\makeatother

\providecommand\theoremname{Theorem}
\providecommand\propositionname{Proposition}
\providecommand\remarkname{Remark}
\theoremstyle{remark}
\newtheorem{rem}[thm]{\protect\remarkname}
\begin{document}
\global\long\def\set#1#2{\left\{  #1~:~#2\right\}  }%
\global\long\def\rmi{\mathbf{\textrm{i}}}%
\global\long\def\rme{\mathbf{\textrm{e}}}%
\global\long\def\rmd{\mathbf{\textrm{d}}}%
\global\long\def\id{\mathbf{1}}%
\global\long\def\d{\partial}%
\global\long\def\Z{\mathbb{Z}}%
\global\long\def\T{\mathbb{T}}%
\global\long\def\R{\mathbb{R}}%
\global\long\def\C{\mathbb{C}}%
\global\long\def\N{\mathbb{N}}%
\global\long\def\Q{\mathbb{Q}}%
\global\long\def\D{\mathcal{D}}%
\global\long\def\A{\mathcal{A}}%
\global\long\def\CS{C_{n}(\D)}%
\global\long\def\sgn#1{\text{sgn}\left(#1\right)}%

\title{Quantum graph resonance choreography}
\thanks{Dedicated to our teacher and mentor, Uzy Smilansky, on the occasion
of his 86-th anniversary.}
\author{Ram Band}
\affiliation{Department of Mathematics, Technion--Israel Institute of Technology,
Haifa 3200003, Israel}
\affiliation{Helen Diller Quantum Center, Technion--Israel Institute of Technology,
Haifa 3200003, Israel}
\author{Jiří Lipovský}
\affiliation{Department of Physics, Faculty of Science, University of Hradec Králové,
Rokitanského 62, 500 03 Hradec Králové, Czech Republic}
\author{Gilad Sofer}
\affiliation{Einstein Institute of Mathematics, Hebrew University of Jerusalem,
Edmond J. Safra Campus, Givat Ram, Jerusalem, Israel}
\begin{abstract}
We consider equilateral quantum graphs with leads and study the dependence
of their resonances on the magnetic fluxes through the graph cycles.
Varying the magnetic fluxes along a closed loop in the space of fluxes
can permute the resonances, with individual resonances ending at the
initial positions of others. We describe these permutations by a monodromy
representation and establish some of their basic properties. We prove
that in the case of a single magnetic flux only the trivial permutation
(the identity) is possible. When the torus parameterizing the magnetic
fluxes is two-dimensional, we show that a small loop around a flux
at which two resonances coincide induces a transposition of these
resonances, and we derive a parity rule for loops enclosing such fluxes.
We further prove that generically, when two resonances coincide, their
trajectories meet and split in perpendicular directions. We illustrate
these phenomena with explicit examples. 
\end{abstract}
\maketitle

\section{Introduction}

We consider quantum graphs consisting of a compact core to which finitely
many semi-infinite leads are attached. These graphs possess resonances,
which are wave numbers $k$ in the lower half of the complex plane
for which the stationary Schrödinger equation has a purely outgoing
solution on the leads (see Section~\ref{sec:model} for the precise
definition, and Ref.~\citep{Lipovsky2016} for a review). Magnetic
fluxes may be introduced through the cycles of the graph, and varying
those fluxes causes the resonances to move. The magnetic fluxes are
defined modulo $2\pi$, and the space of magnetic parameters is thus
a torus, whose dimension is the number of independent graph cycles
(i.e. the first Betti number of the graph). Changing the magnetic
fluxes along a loop on this torus returns the set of resonances to
itself, but may permute the individual resonances. We refer to this
phenomenon as resonance exchange. A second phenomenon occurs when
distinct resonances meet during their motion, forming a multiple resonance.
The two phenomena are closely related: the permutation induced by
a loop does not change when the loop is deformed, as long as no multiple
resonance occurs along the way. Resonance exchange is therefore a
topological feature of the resonances, governed by the fluxes where
multiple resonances occur. This suggests studying which permutations
can occur, and how they are determined by the multiple resonances.
We refer to the full flux-dependent motion of the resonances, including
both phenomena, as resonance choreography (a term inspired by \citep{BerryPopescu2010}).
Quantum graph resonance trajectories depending not on the magnetic
flux but on the edge lengths of the graph were studied earlier in
\citep{ExnerLipovsky2010}, and trajectories depending on the magnetic
flux were computed for the lasso graph in \citep{exner1997magnetoresonances}.
A similar phenomenon of exchanging eigenvalues of compact quantum graphs was
called quantum holonomy in \citep{CheonTanaka09,CheonTanakaTurek2013}.

\begin{figure}
\includegraphics[scale=0.9]{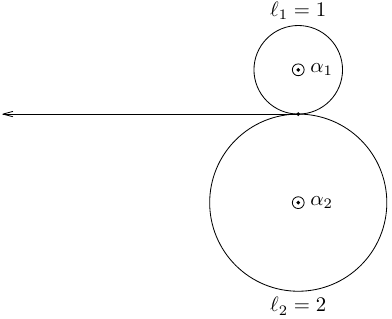}\caption{Figure-eight graph with a single lead}
\label{fig: Figure-8-graph} 
\end{figure}

\begin{figure}
\includegraphics[scale=0.9]{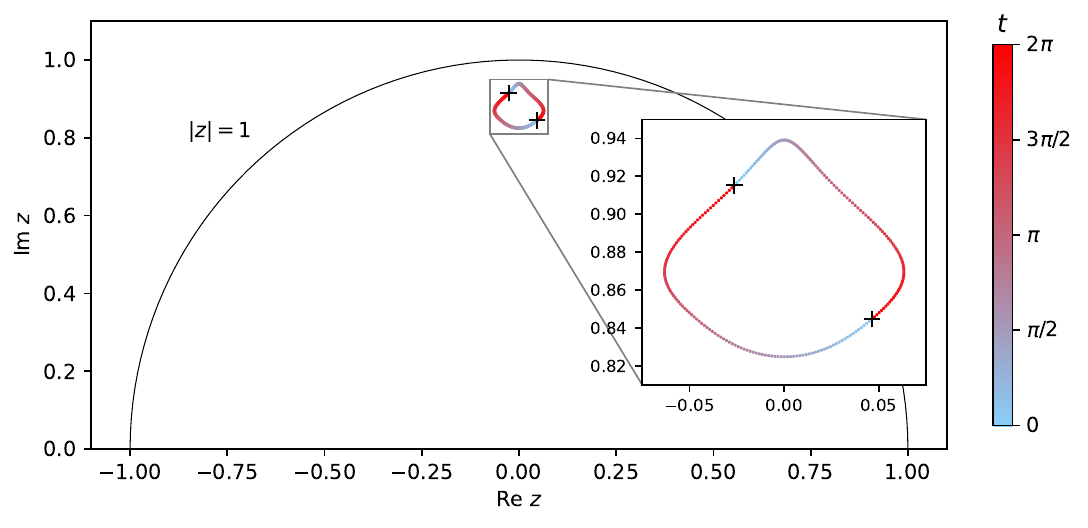}\caption{Trajectories of two resonances for the figure-eight graph  for a loop
in the magnetic torus defined by $\left(\alpha_{1}\left(t\right),\alpha_{2}\left(t\right)\right)=\left(-1.571,2.783\right)+0.05\left(\cos\left(t\right),\sin\left(t\right)\right)$,
with $t\in[0,2\pi)$. The trajectories are plotted in the upper
unit half-disk $|z|\protect\leq1$, $Im\left(z\right)\protect\geq0$
using the variable $z=\mathrm{e}^{-\mathrm{i}k\ell}$ (see details
in Subsection~\ref{subsec: z-plane}). The value of the parameter
$t$ is marked by the color coding (visible online), ranging
from light blue ($t=0$) to red ($t=2\pi$). The initial positions
of the two resonances ($t=0$) are marked by the black crosses.}
\label{fig: Figure-8-graph-trajectory} 
\end{figure}

We demonstrate these phenomena for the figure-eight graph in Fig.~\ref{fig: Figure-8-graph},
which has two independent cycles and hence a two-dimensional torus
of magnetic fluxes. We assume the standard continuity-Kirchhoff conditions
at the central vertex and impose the magnetic fluxes $\alpha_{1}$
and $\alpha_{2}$ in the two independent cycles of lengths $\ell_{1}=1$
and $\ell_{2}=2$. Figure~\ref{fig: Figure-8-graph-trajectory} shows
that when the fluxes go once around a small loop, the two resonances exchange their initial positions.
Our goal is to give a more general description of this phenomenon.
For equilateral graphs, the resonances are the roots of a polynomial
whose coefficients depend on the fluxes, and we express resonance
exchange through the monodromy of the roots of a polynomial depending
on parameters.

The paper is organized as follows. In Section~\ref{sec:model} we
introduce the model, reduce the resonance problem to a polynomial
equation, and define the singular set of fluxes at which resonances
coincide. Section~\ref{sec:local-geometry} studies the local geometry
of this singular set. We also prove that two resonances which meet
and split do so in perpendicular directions. In Section~\ref{sec:monodromy}
we associate with every loop of fluxes that avoids the singular set
a permutation of the resonances, and show that this gives a monodromy
representation. We prove that a single flux never induces a resonance
exchange. For two fluxes, we show that a small loop around a nondegenerate
strong singularity induces a transposition, and that the sign of the
permutation induced by a loop bounding a region is determined by the
number of strong singularities inside it. Section~\ref{sec:three-resonance-example}
presents a two-flux example with three resonances and illustrates
the phenomena mentioned above using this example. Finally, Appendix~\ref{subsec:figure-eight-derivation}
contains the computation of the secular polynomial of the figure-eight
graph from Fig. \ref{fig: Figure-8-graph}.

\section{The model}

\label{sec:model}

\subsection{Metric graphs}

We consider a noncompact metric graph $\Gamma$ consisting of a compact
core to which finitely many semi-infinite leads are attached. We write
$\mathcal{V}$ for its vertex set, $\mathcal{E}_{\mathrm{int}}$ for
its set of finite internal edges, and $\mathcal{E}_{\mathrm{ext}}$
for its set of external edges. Each $e\in\mathcal{E}_{\mathrm{int}}$
is identified with a finite interval $[0,\ell_{e}]$, whereas each
$e\in\mathcal{E}_{\mathrm{ext}}$ is identified with the half-line
$[0,\infty)$.

The Hilbert space associated with $\Gamma$ is 
\begin{equation}
\mathcal{H}=\bigoplus_{e\in\mathcal{E}_{\mathrm{int}}}L^{2}(0,\ell_{e})\oplus\bigoplus_{e\in\mathcal{E}_{\mathrm{ext}}}L^{2}(0,\infty).
\end{equation}
On functions $f=(f_e)$ with $f_e\in H^2$ on each edge, the magnetic Laplacian $H_{\mathbf{A}}$ acts through
the differential expression 
\begin{equation}
(H_{\mathbf{A}}f)_{e}=-\left(\frac{\rmd}{\rmd x}-\rmi A_{e}(x)\right)^{2}f_{e},
\end{equation}
where $A_{e}$ is a continuous, real-valued magnetic potential \citep{kostrykin2003quantum}.
We take $A_{e}=0$ on the external edges, so that the magnetic potential
is supported on the compact core.

We impose the standard continuity-Kirchhoff conditions at every vertex
$v\in\mathcal{V}$, where $e\sim v$ means that the edge $e$ is incident
to $v$: 
\begin{align}
 & f_{e_{i}}\left(v\right)=f_{e_{j}}\left(v\right)=:f\left(v\right),\quad\forall e_{i},e_{j}\sim v,\\
 & \sum_{e\sim v}\partial^{\mathbf{A}}_{\nu_{e}}f_{e}(v)=0,
\end{align}
where $\partial^{\mathbf{A}}_{\nu_{e}}f_{e}(v)$ is the magnetic derivative
in the outgoing direction (the edge $e\sim v$ being parametrized
so that $v$ corresponds to $x=0$): 
\begin{equation}
\partial^{\mathbf{A}}_{\nu_{e}}f_{e}(v):=\left(\frac{\rmd}{\rmd x}-\rmi A_{e}(v)\right)f_{e}.\label{eq:magnetic-derivative}
\end{equation}

We call $k\in\C$ a \emph{resonance} if there exists a nonzero generalized
eigenfunction satisfying 
\begin{equation}
H_{\mathbf{A}}f=k^{2}f
\end{equation}
and the vertex conditions, which is also purely outgoing on every
lead, i.e. that 
\begin{equation}
f_{e}(x)=c_{e}\rme^{\rmi kx},
\end{equation}
where the lead is parametrized by $x\in[0,\infty)$. This convention
permits $c_{e}=0$ on every lead. Consequently, an eigenfunction supported
entirely on the compact core is included among the outgoing solutions.

With this convention, resonances lie in the closed lower half-plane,
and there are no bound-state poles on the positive imaginary axis:
for $Im\left(k\right)>0$ an outgoing solution decays on the leads,
so it would be an $L^{2}$ eigenfunction of $H_{\mathbf{A}}$ with
eigenvalue $k^{2}\notin[0,\infty)$, whereas $H_{\mathbf{A}}$ is
self-adjoint and nonnegative, see \citep[thm. 5.2]{Lipovsky2016}.

\subsection{Discrete graphs}\label{subsec:Discrete-graphs}

Let $G=(\mathcal{V},\mathcal{E})$ be a locally finite discrete graph
consisting of a finite core with finitely many discrete leads attached.
A discrete lead $\mathfrak{l}$ is a semi-infinite linear chain of
vertices $(\mathfrak{l},1),(\mathfrak{l},2),\ldots$, with $(\mathfrak{l},n)$
adjacent to $(\mathfrak{l},n+1)$, whose first vertex $(\mathfrak{l},1)$
is joined to a vertex of the finite core. Thus every vertex of the
lead has degree two in the full graph. This is the lead model used,
for example, in \citep[sec. 2.1]{Smilansky2009}. We denote by $D$
the diagonal degree matrix and by $A_{\alpha}$ the magnetic adjacency
matrix,
\begin{equation}
\left(A_{\alpha}\psi\right)\left(v\right)=\sum_{e=\left(v,u\right)}e^{i\alpha_{e}}\psi\left(u\right),\label{eq:lap-eval}
\end{equation}
where the reversal $\overline{e}$ of the oriented edge $e$ satisfies
$\alpha_{\overline{e}}=-\alpha_{e}$. The normalized magnetic Laplacian
is 
\begin{equation}
L_{\alpha}=I-D^{-1/2}A_{\alpha}D^{-1/2}.\label{eq:norm-lap}
\end{equation}
In particular, at a lead vertex $(\mathfrak{l},n)$ with $n\geq2$,
\begin{equation}
(L_{\alpha}\psi)(\mathfrak{l},n)=\psi(\mathfrak{l},n)-\frac{1}{2}\bigl(\psi(\mathfrak{l},n-1)+\psi(\mathfrak{l},n+1)\bigr),
\end{equation}
following the convention of no magnetic phases at the leads \footnote{One can choose a gauge in which this is the case.}.

There is a well-known spectral correspondence between compact equilateral
metric graphs and the associated discrete graphs. For the magnetic
Laplacian, it is described in, e.g., \citep[thm. 2.3]{Band2014},
and treated thoroughly in \citep{Pankrashkin2006,Post2008}. For completeness,
we give the metric-to-discrete correspondence below and then show
its connection to resonances. 
\begin{prop}[Equilateral reduction]
\label{prop: metric-discrete}Let $\Gamma$ consist of a finite metric
core and finitely many leads. Assume that every finite edge has length
$\ell>0$, and subdivide each lead into a chain of edges of length
$\ell$ connected via degree-two vertices. Impose the continuity-Kirchhoff
condition at every vertex, and assume that the magnetic potential
vanishes on the leads. Let $G=(\mathcal{V},\mathcal{E})$ be the resulting
discrete graph, with loops and multiple edges counted with their incidences.

Choose an orientation for each edge $e$, writing $e=(v,u)$ when
the coordinate increases from $v$ to $u$. Denote by $\bar{e}$ the
oppositely oriented edge, and define the magnetic phases by 
\begin{equation}
\alpha_{e}:=-\int^{u}_{v}A_{e}(s)\rmd s\pmod{2\pi},\qquad\alpha_{\overline{e}}=-\alpha_{e}.\label{eq:tot-flux}
\end{equation}
Fix $k\in\mathbb{C}$ such that $\sin(k\ell)\neq0$. Then the map
\begin{equation}
f\mapsto\psi,\qquad\psi(v)=\sqrt{\deg(v)}f(v)
\end{equation}
is a linear bijection between the space of edgewise $H^{2}_{\mathrm{loc}}$
solutions of $(H_{\mathbf{A}}-k^{2})f=0$ satisfying the continuity-Kirchhoff
conditions and the space of solutions of 
\begin{equation}
L_{\alpha}\psi=(1-\cos(k\ell))\psi.
\end{equation}
\end{prop}

\begin{proof}
Let $f$ be an $H^{2}_{\mathrm{loc}}$ solution of $(H_{\mathbf{A}}-k^{2})f=0$
satisfying the continuity-Kirchhoff conditions. Define 
\begin{equation}
\widetilde{f}_{e}(x):=\exp\left(-\rmi\int^{x}_{0}A_{e}(s)\rmd s\right)f_{e}(x).\label{eq: f_to_tilde=00003D00007Bf=00003D00007D}
\end{equation}
Then $-\widetilde{f}_{e}''=k^{2}\widetilde{f}_{e}$, and it satisfies
\begin{equation}
\widetilde{f}_{e}(0)=f(v),\qquad\widetilde{f}_{e}(\ell)=\rme^{\rmi\alpha_{e}}f(u).
\end{equation}
Since $\sin\left(k\ell\right)\neq0$, we get that 
\begin{equation}
\widetilde{f}_{e}(x)=\frac{\sin(k(\ell-x))}{\sin(k\ell)}f(v)+\frac{\sin(kx)}{\sin(k\ell)}\rme^{\rmi\alpha_{e}}f(u),\qquad0\leq x\leq\ell,\label{eq: tilde=00003D00007Bf=00003D00007D_explicit}
\end{equation}
is the unique solution of $-\widetilde{f}_{e}''=k^{2}\widetilde{f}_{e}$
with these endpoint values. Combining \eqref{eq: f_to_tilde=00003D00007Bf=00003D00007D},
\eqref{eq: tilde=00003D00007Bf=00003D00007D_explicit} and taking
the magnetic derivative we get 
\[
\partial^{\mathbf{A}}_{\nu_{e}}f_{e}(v)=\frac{k}{\sin\left(k\ell\right)}\left(e^{i\alpha_{e}}f\left(u\right)-\cos\left(k\ell\right)f\left(v\right)\right),
\]
and so the Kirchhoff condition gives 
\begin{align*}
 & 0=\sum_{e\sim v}\partial^{\mathbf{A}}_{\nu_{e}}f_{e}(v)=\sum_{u\sim v}\frac{k}{\sin\left(k\ell\right)}\left(e^{i\alpha_{e}}f\left(u\right)-\cos\left(k\ell\right)f\left(v\right)\right)\\
\Rightarrow & \sum_{u\sim v}e^{i\alpha_{e}}f\left(u\right)=\deg\left(v\right)\cos\left(k\ell\right)f\left(v\right).
\end{align*}
Setting $\psi\left(v\right)=\sqrt{\deg\left(v\right)}f\left(v\right)$
we obtain 
\begin{align}
L_{\alpha}\psi\left(v\right) & =\psi\left(v\right)-\frac{1}{\sqrt{\deg\left(v\right)}}\sum_{u\sim v}\frac{e^{i\alpha_{e}}}{\sqrt{\deg\left(u\right)}}\psi\left(u\right)\\
 & =\left(1-\cos(k\ell)\right)\psi\left(v\right).
\end{align}

Conversely, let $\psi$ solve the discrete equation and set $f(v)=\psi(v)/\sqrt{\deg(v)}$.
Define $\widetilde{f}_{e}$ on each edge by the interpolation formula
\eqref{eq: tilde=00003D00007Bf=00003D00007D_explicit} and put 
\begin{equation}
f_{e}(x)=\exp\left(\rmi\int^{x}_{0}A_{e}(s)\rmd s\right)\widetilde{f}_{e}(x).\label{eq:interpolated-f}
\end{equation}
These functions have the prescribed vertex values and satisfy the
eigenvalue equation. Reversing the calculation above shows that the
discrete eigenvalue equation implies the magnetic Kirchhoff condition
at every vertex. Uniqueness of the edge interpolation formula \eqref{eq: tilde=00003D00007Bf=00003D00007D_explicit}
proves injectivity of the map $f\mapsto\psi$, and the inverse construction,
described here, proves surjectivity. 
\end{proof}

Next, we verify that the metric-discrete correspondence above preserves
the resonance condition for graphs with leads. See \citep[sec. 5, 7]{Lipovsky2016}
for a review of this condition for quantum graphs with leads. On a
discrete lead, the equation 
\begin{equation}
L_{\alpha}\psi\left(v\right)=\left(1-\cos(k\ell)\right)\psi\left(v\right)=:\lambda\left(k\right)\psi\left(v\right)\label{eq:eval-discrete}
\end{equation}
reduces for $n\geq2$ to 
\begin{equation}
\psi\left(\mathfrak{l},n+1\right)-2\cos\left(k\ell\right)\psi\left(\mathfrak{l},n\right)+\psi\left(\mathfrak{l},n-1\right)=0.\label{eq:-1}
\end{equation}
We say that this solution is outgoing precisely when 
\begin{equation}
\psi(\mathfrak{l},n+1)=\rme^{\rmi k\ell}\psi(\mathfrak{l},n),
\end{equation}
for all sufficiently large $n$. Under the bijection in the proof above, this is
equivalent to $f(x)=c\rme^{\rmi kx}$ on the corresponding metric
lead. Consequently, away from the exceptional Dirichlet values $\sin(k\ell)=0$,
$k$ is a metric-graph resonance if and only if the discrete eigenvalue
equation (\ref{eq:eval-discrete}) has a nonzero solution satisfying
the outgoing condition on every lead.

The excluded Dirichlet values may support compactly supported modes
and must be considered separately.

\subsection{Resonance representation in the $z$-plane}

\label{subsec: z-plane}

We will consider graphs whose finite-length edges (all edges except
the leads) are all of the same length $\ell$, i.e. graphs that have
an equilateral core. Proposition~\ref{prop: metric-discrete} implies
that the resonances of such graphs are periodic, i.e., invariant under
$k\mapsto k+2\pi/\ell$. This motivates us to set 
\begin{equation}
z:=\rme^{-\rmi k\ell},\label{eq:z-definition}
\end{equation}
and consider the resonances in terms of their $z$ value. Under this
transformation, $Im\left(k\right)\leq0$ corresponds to $|z|\leq1$,
so resonances in the closed lower half-plane are represented by points
in the closed unit disk $\D:=\{z\in\C:|z|\leq1\}$. The boundary circle
$|z|=1$ corresponds to real $k$, and the points $z=\pm1$ correspond
to the Dirichlet values $\sin(k\ell)=0$ excluded above. The dispersion relation \eqref{eq:eval-discrete}
becomes 
\begin{equation}
\lambda\left(z\right)=1-\frac{1}{2}\left(z+z^{-1}\right).\label{eq:z-dispersion}
\end{equation}
After imposing the outgoing conditions and eliminating the infinite
leads, the resonance equation is the determinant of a finite matrix
whose entries are Laurent polynomials in $z$. Multiplication by a
suitable power of $z$ therefore produces a polynomial secular equation
(see, e.g., \citep{BandBerkolaikoSmilansky2012}), 
\begin{equation}
p_{\alpha}(z)=0,\label{eq:general-secular-polynomial}
\end{equation}
where $\alpha$ denotes the vector of magnetic fluxes through the
independent cycles of the graph.

As an example, for the figure-eight graph displayed in the introduction,
with magnetic fluxes $\alpha_{1}$ and $\alpha_{2}$, the corresponding
secular polynomial is 
\begin{equation}
p_{\alpha_{1},\alpha_{2}}(z)=z^{4}-\frac{4}{5}\cos(\alpha_{1})z^{3}+\frac{4}{5}\bigl(1-\cos(\alpha_{2})\bigr)z^{2}-\frac{4}{5}\cos(\alpha_{1})z+\frac{3}{5}.\label{eq:figure-eight-polynomial}
\end{equation}
The direct computation, via a reduction to a discrete graph, is given
in Appendix~\ref{subsec:figure-eight-derivation}.

The polynomial in Eq. \eqref{eq:general-secular-polynomial} has real
coefficients, which implies that every non-real zero is accompanied
by its complex conjugate. We may therefore retain one zero from each
conjugate pair, choosing the representative in 
\begin{equation}
\D_{+}:=\{z\in\D:Im\left(z\right)\geq0\}.\label{eq:upper-half-disk}
\end{equation}
For the figure-eight polynomial (\ref{eq:figure-eight-polynomial}),
at fluxes where all four zeros are non-real, we write them as $z_{1},z_{2},\overline{z_{1}},\overline{z_{2}}$
with $Im\left(z_{1}\right),Im\left(z_{2}\right)>0$, and follow $z_{1}$
and $z_{2}$. If instead one conjugate pair splits into two real zeros,
there are three zeros in $\D_{+}$: these two and the upper-half-plane
member of the remaining conjugate pair. 

Figure \ref{fig: Figure-8-graph-trajectory} shows the two upper-half-plane
trajectories for the circle in the magnetic torus parametrized by
$\left(\alpha_{1}\left(t\right),\alpha_{2}\left(t\right)\right)=\left(-1.571,2.783\right)+0.05\left(\cos\left(t\right),\sin\left(t\right)\right)$
with $t\in[0,2\pi)$. This trajectory encircles a point in the
strong singular set (see Subsection \ref{subsec: magnetic space}
for more details).

\subsection{Magnetic space and singular sets}

\label{subsec: magnetic space}

Let $\beta$ be the number of independent cycles carrying magnetic
flux. The magnetic parameter space is the torus 
\begin{equation}
\A:=(\R/2\pi\Z)^{\beta}\cong\T^{\beta},\qquad\alpha=(\alpha_{1},\ldots,\alpha_{\beta})\in\A,\label{eq:magnetic-torus}
\end{equation}
where each $\alpha_{j}$ equals the sum of the oriented edge phases
from Eq. \eqref{eq:tot-flux} around the given cycle. Define the multiple-root
set, also called the singular set, by 
\begin{equation}
\mathcal{S}:=\left\{ \alpha\in\A:\text{there is a }z\in\D\text{ with }p_{\alpha}(z)=\partial_{z}p_{\alpha}(z)=0\right\} .\label{eq:full-singular-set}
\end{equation}
At a point $\alpha_{0}\in\mathcal{S}$, a root $z_{0}\in\D$ of $p_{\alpha_{0}}$
has multiplicity exactly $r$ if 
\begin{equation}
p_{\alpha_{0}}(z_{0})=\partial_{z}p_{\alpha_{0}}(z_{0})=\cdots=\partial^{r-1}_{z}p_{\alpha_{0}}(z_{0})=0,\qquad\partial^{r}_{z}p_{\alpha_{0}}(z_{0})\neq0.\label{eq:root-multiplicity-characterization}
\end{equation}

\begin{figure}[htbp]
\centering \includegraphics[width=0.4\linewidth]{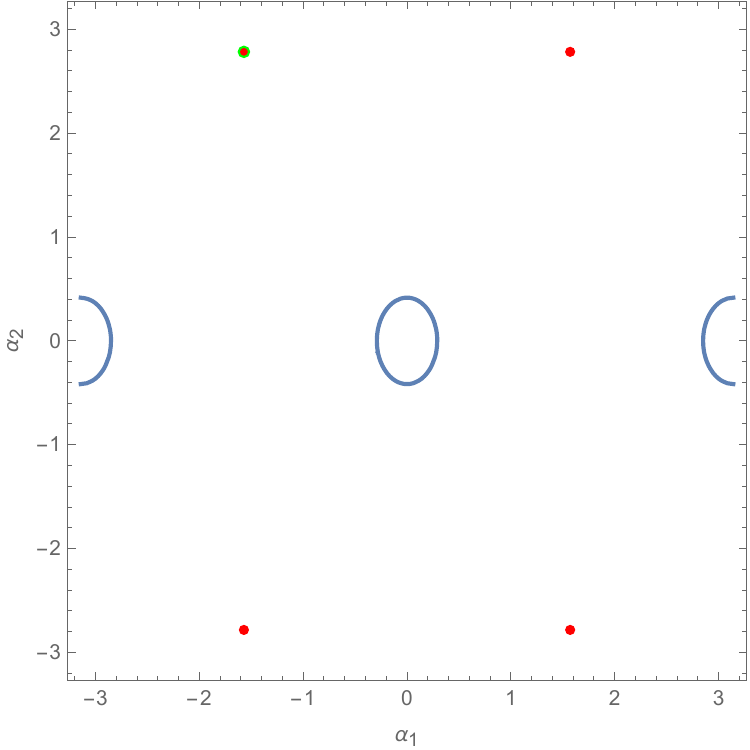}
\caption{The weak (blue) and strong (red) singular sets of the figure-eight
graph from Fig. \ref{fig: Figure-8-graph}, for $(\alpha_{1},\alpha_{2})\in(-\pi,\pi]^{2}$.
The trajectory in the flux space corresponding to the resonance trajectory
in Fig. \ref{fig: Figure-8-graph-trajectory} is marked by the green
circle which encircles the red point singularity on the top left of the figure.}
\label{fig: flux_space_12_1} 
\end{figure}

The conjugation symmetry motivates us to separate $\mathcal{S}$ into
two parts as follows. We define the weak singular set by 
\begin{equation}
\mathcal{S}_{\mathrm{w}}:=\left\{ \alpha\in\A:\text{there is an }x\in\D\cap\R\text{ with }p_{\alpha}(x)=\partial_{z}p_{\alpha}(x)=0\right\} .\label{eq:weak-singular-set}
\end{equation}
Define the strong singular set by 
\begin{equation}
\mathcal{S}_{\mathrm{s}}:=\mathcal{S}\backslash\mathcal{S}_{\mathrm{w}}.\label{eq:strong-singular-set}
\end{equation}
We shall see below that both these sets are useful for characterizing
the different possibilities for resonances moving in the complex plane
(or more specifically in $\D_{+}$). The two singular sets of the
figure-eight graph are displayed in Fig. \ref{fig: flux_space_12_1}.

\section{Local geometry of double resonances}

\label{sec:local-geometry}

\subsection{Generic codimensions}

We study here the generic codimension of the singular set $\mathcal{S}$.
To do so, we introduce a non-degeneracy assumption, which takes a
different form for weak and strong singularities.

A strong singularity $\alpha_{0}\in\mathcal{S}_{\mathrm{s}}$ is called
non-degenerate if every multiple root $z_{0}\in\D$ satisfies 
\begin{equation}
\partial^{2}_{z}p_{\alpha_{0}}(z_{0})\neq0\label{eq:strong-nondegeneracy}
\end{equation}
and, for each such root, there are two flux coordinates $\alpha_{j},\alpha_{\ell}$
for which 
\begin{equation}
\partial_{\alpha_{j}}p_{\alpha_{0}}(z_{0}),\ \partial_{\alpha_{\ell}}p_{\alpha_{0}}(z_{0})\quad\text{are linearly independent over }\R.\label{eq:flux-derivative-independence}
\end{equation}
A weak singularity $\alpha_{0}\in\mathcal{S}_{\mathrm{w}}$ is called
non-degenerate if every multiple real root $x_{0}\in\D\cap\R$ satisfies
\begin{equation}
\partial^{2}_{z}p_{\alpha_{0}}(x_{0})\neq0,\qquad\nabla_{\alpha}p_{\alpha_{0}}(x_{0})\neq0.\label{eq:weak-nondegeneracy}
\end{equation}

\begin{thm}[Generic codimensions]
Let $\alpha_{0}\in\mathcal{S}$ be a nondegenerate singularity. Assume
that all zeros of $p_{\alpha_{0}}$ are simple except for one double
root in the weak case, or one conjugate pair of double roots in the
strong case. There is a neighborhood $\mathcal{N}$ of $\alpha_{0}$
such that:

$\bullet$ if $\alpha_{0}$ is a strong singularity, then $\mathcal{S}_{\mathrm{s}}\cap\mathcal{N}$
is a submanifold of $\A$ of codimension two,

$\bullet$ if $\alpha_{0}$ is a weak singularity, then $\mathcal{S}_{\mathrm{w}}\cap\mathcal{N}$
is a submanifold of $\A$ of codimension one. 
\end{thm}

\begin{proof}
Suppose first that $\alpha_{0}$ is a strong singularity, and let
$z_{0}$ be the double root in the upper half-plane. The multiple-root
equations are 
\begin{equation}
p_{\alpha}(z_{0})=0,\qquad\partial_{z}p_{\alpha}(z_{0})=0\label{eq:strong-double-root-equations}
\end{equation}
Since $\partial^{2}_{z}p_{\alpha_{0}}(z_{0})\neq0$, the implicit-function
theorem can be used to solve the second equation locally. Explicitly,
there exist a neighborhood $\mathcal{N}$ of $\alpha_{0}$, a neighborhood
$U\subset\C\setminus\R$ of $z_{0}$, and a smooth map $\zeta:\mathcal{N}\to U$
with $\zeta(\alpha_{0})=z_{0}$, such that for $(\alpha,z)\in\mathcal{N}\times U$
we have $\partial_{z}p_{\alpha}(z)=0$ if and only if $z=\zeta(\alpha)$.
Substituting into the first equation of (\ref{eq:strong-double-root-equations})
gives 
\begin{equation}
h(\alpha):=p_{\alpha}(\zeta(\alpha))=0.\label{eq:implicit-zero}
\end{equation}
At $\alpha_{0}$, 
\begin{equation}
\partial_{\alpha_{j}}h(\alpha_{0})=(\partial_{\alpha_{j}}p_{\alpha_{0}})\left(\zeta(\alpha_{0})\right)+\partial_{z}p_{\alpha_{0}}\left(\zeta(\alpha_{0})\right)\partial_{\alpha_{j}}\zeta(\alpha_{0})=\partial_{\alpha_{j}}p_{\alpha_{0}}(z_{0}),\label{eq:chain}
\end{equation}
where we have used $\partial_{z}p_{\alpha_{0}}(z_{0})=0$. The condition
in Eq. \eqref{eq:flux-derivative-independence} therefore implies
that the gradients of $Re\left(h\right),Im\left(h\right)$ are linearly
independent at $\alpha_{0}$: they are the two rows of the real $2\times\beta$
matrix whose columns are the vectors $\partial_{\alpha_{j}}p_{\alpha_{0}}(z_{0})\in\C\cong\R^{2}$,
and two of these columns are independent. Since surjectivity of $\rmd h$
is an open condition, after possibly shrinking $\mathcal{N}$, the
map $h:\mathcal{N}\to\C\cong\R^{2}$ is a submersion, and so $h^{-1}(0)$
is a submanifold of $\mathcal{N}$ of codimension two. Near $z_{0}$,
a multiple root occurs precisely when $h(\alpha)=0$, in which case
the multiple root is $\zeta(\alpha)$. Since $p_{\alpha}$ has real
coefficients, $p_{\alpha}(\overline{z})=\overline{p_{\alpha}(z)}$,
so a double root then also occurs at $\overline{\zeta(\alpha)}$,
near the other double root $\overline{z_{0}}$ of $p_{\alpha_{0}}$.
All remaining zeros of $p_{\alpha_{0}}$ are simple and remain simple
for nearby fluxes. After shrinking $\mathcal{N}$, these are therefore
the only possible double roots, and both occur away from the real
axis. Thus 
\begin{equation}
\mathcal{S}_{\mathrm{s}}\cap\mathcal{N}=h^{-1}(0).\label{eq:local-submanifold}
\end{equation}

Now suppose that $\alpha_{0}$ is a weak singularity, with double
root $x_{0}\in\R$. Applying the same implicit function argument to
$\partial_{z}p_{\alpha}(x)=0$ provides a real solution $x=\xi(\alpha)$
to the equation. Then 
\begin{equation}
g(\alpha):=p_{\alpha}(\xi(\alpha))\label{eq:implicit}
\end{equation}
is real-valued (because $p_{\alpha}$ has real coefficients and $\xi(\alpha)\in\R$),
and, by the chain rule as in Eq. \eqref{eq:chain}, 
\begin{equation}
\nabla_{\alpha}g(\alpha_{0})=\nabla_{\alpha}p_{\alpha_{0}}(x_{0})\neq0\label{eq:nonzero-diff}
\end{equation}
by Eq. \eqref{eq:weak-nondegeneracy}. Hence $g^{-1}(0)$ has codimension
one. All other zeros of $p_{\alpha_{0}}$ are simple and remain simple
for nearby fluxes, so 
\begin{equation}
\mathcal{S}_{\mathrm{w}}\cap\mathcal{N}=g^{-1}(0)\label{eq:local-submanifold-1}
\end{equation}
after possibly shrinking $\mathcal{N}$. 
\end{proof}

If several distinct resonance ``collisions'' occur at the same flux,
this argument applies to each multiple root separately. Nevertheless,
the resulting collision sets can intersect, thus creating a resonance
of multiplicity larger than two, so the singular set at the corresponding
neighborhood need not be a submanifold. 
\begin{rem}
At a nondegenerate singularity, every multiple root lies in the open
unit disk: if $\alpha_{0}$ is nondegenerate and $z_{0}$ is a multiple
root of $p_{\alpha_{0}}$, then $|z_{0}|<1$. Indeed, in the strong
case, Eq. \eqref{eq:flux-derivative-independence} says that the real
Jacobian matrix of $(\alpha_{j},\alpha_{\ell})\mapsto p_{\alpha}(z)\in\C\cong\R^{2}$
is invertible at $(\alpha_{0},z_{0})$. By the implicit-function theorem,
for every $z$ near $z_{0}$ there is a flux $\alpha$ near $\alpha_{0}$
with $p_{\alpha}(z)=0$. In the weak case the same holds for real
$z$ near $z_{0}$, by Eq. \eqref{eq:weak-nondegeneracy}. If $|z_{0}|=1$,
this would produce zeros of $p_{\alpha}$ outside $\D$, contradicting
the fact that all zeros of $p_{\alpha}$ lie in $\D$. 
\end{rem}

\subsection{Orthogonal meeting and splitting}

We now consider the scenario where two resonances meet each other
and then split. Let $\alpha(t)$ be a smooth path through a singularity
$\alpha_{0}=\alpha(0)\in\mathcal{S}$, and let $z_{0}\in\D$ be a
double zero of $p_{\alpha_{0}}$: 
\begin{equation}
p_{\alpha_{0}}(z_{0})=\partial_{z}p_{\alpha_{0}}(z_{0})=0,\qquad\partial^{2}_{z}p_{\alpha_{0}}(z_{0})\neq0.\label{eq:simple-double-root-assumptions}
\end{equation}
Assume that the path crosses the singular set transversally, in the
sense that $p_{\alpha(t)}(z_{0})$, evaluated at the collision point
$z_{0}$, has a nonzero derivative along the path: 
\begin{equation}
a:=\left.\frac{\rmd}{\rmd t}p_{\alpha(t)}(z_{0})\right|_{t=0}=\left.\left(\nabla_{\alpha}p_{\alpha(t)}(z_{0})\right)\cdot\alpha'(t)\right|_{t=0}\neq0.\label{eq:path-transversality}
\end{equation}

Here $a$ is also the derivative along the path of the critical value
$h(\alpha)=p_{\alpha}(\zeta(\alpha))$, where $\zeta(\alpha)$ is
the critical point of $p_{\alpha}$ near $z_{0}$ (see Eqs. \eqref{eq:implicit-zero}
and \eqref{eq:chain}). If $\alpha_{0}$ is non-degenerate, the condition
$a\neq0$ therefore excludes only paths tangent to $\mathcal{S}$
at $\alpha_{0}$. Writing $z=z_{0}+\varepsilon$, Taylor expansion
at $(z_{0},\alpha_{0})$ gives 
\begin{equation}
0=at+\frac{1}{2}\partial^{2}_{z}p_{\alpha_{0}}(z_{0})\varepsilon^{2}+O\bigl(t^{2}+|t\varepsilon|+|\varepsilon|^{3}\bigr).\label{eq:double-root-taylor-expansion}
\end{equation}
Consequently, the two roots have the local form 
\begin{equation}
z_{\pm}(t)=z_{0}\pm c\sqrt{t}+O(t),\qquad c^{2}=-\frac{2a}{\partial^{2}_{z}p_{\alpha_{0}}(z_{0})}.\label{eq:square-root-branches}
\end{equation}

Equation~\eqref{eq:square-root-branches} yields 
\begin{equation}
z_{+}(t)-z_{-}(t)=\begin{cases}
2c\sqrt{t} & t>0\\
2\rmi c\sqrt{|t|} & t<0
\end{cases}+O(t)\label{eq: resonance_diff}
\end{equation}
Thus the leading difference is multiplied by $\rmi$ as the path crosses
the singular flux. We summarize this in the following theorem. 
\begin{thm}[Orthogonal meeting and splitting]
Under the assumptions in Eqs. \eqref{eq:simple-double-root-assumptions}
and \eqref{eq:path-transversality}, as $t$ increases through $0$,
the two resonances approach $z_{0}$ from opposite directions, tangentially
to one line, and leave tangentially to the perpendicular line. In
other words, if the incoming directions are $\theta$ and $\theta+\pi$,
the outgoing directions are $\theta+\pi/2$ and $\theta-\pi/2$. 
\end{thm}

\begin{rem}
Note that for two flux parameters, (\ref{eq:path-transversality})
holds automatically at a nondegenerate strong singularity whenever
$\alpha'(0)\neq0$. Indeed, 
\[
a=\partial_{\alpha_{1}}p_{\alpha_{0}}(z_{0})\alpha_{1}'(0)+\partial_{\alpha_{2}}p_{\alpha_{0}}(z_{0})\alpha_{2}'(0).
\]
The two complex derivatives are linearly independent over $\R$, so
$a=0$ would imply $\alpha_{1}'(0)=\alpha_{2}'(0)=0$. 
\end{rem}

\section{Resonance monodromy}

\label{sec:monodromy}

\subsection{The resonance surface and monodromy representation}

Choose $\alpha_{*}\in\A\setminus\mathcal{S}$ and label the $N$ roots
of $p_{\alpha_{*}}$ in $\D_{+}$, and define the resonance surface
\begin{equation}
\mathcal{R}:=\left\{ (\alpha,z)\in\A\times\D_{+}:p_{\alpha}(z)=0\right\} .\label{eq:resonance-surface}
\end{equation}
Over the connected component of $\alpha_{*}$ in the regular magnetic
space 
\begin{equation}
\A_{\mathrm{reg}}:=\A\setminus\mathcal{S},\label{eq:regular-magnetic-space-monodromy}
\end{equation}
the projection $\mathcal{R}_{\mathrm{reg}}\to\A_{\mathrm{reg}}$,
where $\mathcal{R}_{\mathrm{reg}}:=\{(\alpha,z)\in\mathcal{R}:\alpha\in\A_{\mathrm{reg}}\}$
is the part of $\mathcal{R}$ lying over $\A_{\mathrm{reg}}$, is
an $N$-sheeted covering. Indeed, every root is simple there, and
the implicit-function theorem gives a unique local analytic continuation
of each selected resonance. No zero can escape to infinity, because
the degree of $p_{\alpha}$ is constant, and all zeros remain in $\D$,
as explained above. Moreover, a zero cannot cross the real axis over
$\A_{\mathrm{reg}}$: a simple real zero stays real by the conjugation
symmetry, and a nonreal zero could become real only by colliding with
its conjugate, which would produce a multiple root. Hence no zero
enters or leaves $\D_{+}$, and the number $N$ of zeros in $\D_{+}$
is constant over the connected component of $\alpha_{*}$.

Let $\gamma:[0,1]\to\A_{\mathrm{reg}}$ satisfy $\gamma(0)=\gamma(1)=\alpha_{*}$.
Follow each root continuously along $\gamma$, and set $\rho_{\gamma}(i)=j$
if the root initially labeled $i$ ends at the initial position of
root $j$. This defines a permutation $\rho_{\gamma}\in S_{N}$, where
$S_{N}$ is the symmetric group on the $N$ labels. Deforming $\gamma$
within $\A_{\mathrm{reg}}$, with its endpoints fixed, does not change
this permutation. We therefore obtain the monodromy representation
\begin{equation}
\rho:\pi_{1}(\A_{\mathrm{reg}},\alpha_{*})\longrightarrow S_{N}.\label{eq:monodromy-representation}
\end{equation}
With the convention that $\gamma_{1}*\gamma_{2}$ means first following
$\gamma_{2}$ and then $\gamma_{1}$, one has 
\begin{equation}
\rho_{\gamma_{1}*\gamma_{2}}=\rho_{\gamma_{1}}\rho_{\gamma_{2}},\qquad\rho_{\gamma^{-1}}=\rho^{-1}_{\gamma}.\label{eq:monodromy-composition-convention}
\end{equation}
Equivalently, $\rho_{\gamma}$ tracks the endpoints of the lifts of
$\gamma$ to the covering $\mathcal{R}_{\mathrm{reg}}\to\A_{\mathrm{reg}}$.

We now use this representation to describe the permutations generated
by strong singularities and derive constraints on the resulting monodromy.

\subsection{Local transpositions and parity properties}
\begin{prop}[A nondegenerate double resonance gives a transposition]
Let $\beta=2$ and let $\alpha_{0}$ be a nondegenerate strong singularity
in the sense of Eqs.~\eqref{eq:strong-nondegeneracy} and \eqref{eq:flux-derivative-independence}.
The monodromy of a small positively oriented loop about $\alpha_{0}$
exchanges the two selected resonances that meet at each multiple root
$z_{0}\in\D_{+}$ of $p_{\alpha_{0}}$, and fixes all other selected
resonances. 
\end{prop}

\begin{proof}
Expanding as in the derivation of Eq.~\eqref{eq:square-root-branches},
$p_{\alpha}(z_{0}+\varepsilon)=w(\alpha)+\frac{1}{2}\partial^{2}_{z}p_{\alpha_{0}}(z_{0})\varepsilon^{2}+\cdots$,
where $w(\alpha):=\sum^{2}_{j=1}\partial_{\alpha_{j}}p_{\alpha_{0}}(z_{0})(\alpha_{j}-\alpha_{0,j})$.
By Equation~\eqref{eq:flux-derivative-independence}, the map $\alpha\mapsto w(\alpha)$
is a real-linear isomorphism from $\R^{2}$ onto $\C$. Hence $x+\rmi y:=w(\alpha)$
gives local real coordinates $(x,y)$ centered at $\alpha_{0}$, in
which the two roots near $z_{0}$ are, with $c^{2}=-2/\partial^{2}_{z}p_{\alpha_{0}}(z_{0})$,
\begin{equation}
z_{\pm}(x,y)=z_{0}\pm c\sqrt{x+\rmi y}+O\bigl(|x+\rmi y|\bigr),\qquad c\neq0.\label{eq:two-parameter-square-root-form}
\end{equation}
Along the circle $x+\rmi y=r\rme^{\rmi t}$, 
\begin{equation}
z_{\pm}(t)=z_{0}\pm c\sqrt{r}\rme^{\rmi t/2}+O(r).\label{eq:small-circle-square-root}
\end{equation}
After one circuit the square root changes sign, so the two branches
are exchanged. The same computation applies to every other multiple
root of $p_{\alpha_{0}}$ in $\D_{+}$, which is a double root satisfying
the same nondegeneracy conditions. In the corresponding coordinates
the loop winds once around the origin, in one direction or the other,
and therefore also exchanges that pair of resonances. We end the proof
by noting that all other selected roots remain separated when the
circle is small enough. 
\end{proof}

\begin{rem}
For $\beta>2$, a nondegenerate strong singular set has dimension
$\beta-2$. Restricting to a two-dimensional disk transverse to that
set reduces the local calculation to the proposition above. 
\end{rem}

\begin{rem}
In the language of non-Hermitian physics, $\alpha_{0}$ is an exceptional
point \citep{kato1966perturbation}. The exchange of two eigenvalues
along a small loop around an exceptional point was also discussed
in \citep{heiss2012physics}, and observed experimentally in \citep{dembowski2001experimental}.
\end{rem}

For each isolated singular point $s$, choose a based loop $\ell_{s}$
that travels from $\alpha_{*}$ to a small circle around $s$, traverses
the circle once, and returns along the same path. Let 
\begin{equation}
\tau_{s}:=\rho_{\ell_{s}}\label{eq:local-permutation-definition}
\end{equation}
be its local permutation expressed in the labels at $\alpha_{*}$.
If a loop $\gamma$ is homotopic to the concatenation of the  based
loops $\ell_{s_{1}},\ldots,\ell_{s_{r}}$, then 
\begin{equation}
\rho_{\gamma}=\tau_{s_{r}}\cdots\tau_{s_{1}}.\label{eq:product-of-local-permutations}
\end{equation}
Thus the order of the factors is the reverse of the traversal order
under the convention in Eq. \eqref{eq:monodromy-composition-convention}.

Let $\Omega$ be a compact simply connected region in the magnetic
torus $\A$ (with $\beta=2$) such that $\partial\Omega\cap\mathcal{S}=\varnothing$
and $\Omega\cap\mathcal{S}=\left\{ s_{1},...,s_{r}\right\} $, where
each $s_{j}$ is a strong singular point. Let $\rho_{\partial\Omega}$
denote the monodromy of the positively oriented boundary loop $\partial\Omega$
(note that its sign does not depend on the choice of base point).
Applying the sign homomorphism to Eq. \eqref{eq:product-of-local-permutations}
gives 
\begin{equation}
\sgn{\rho_{\partial\Omega}}=\prod^{r}_{j=1}\sgn{\tau_{s_{j}}}.\label{eq:boundary-parity-formula}
\end{equation}
If, for each $s_{j}$, the polynomial $p_{s_{j}}$ has exactly one
multiple root in $\D_{+}$ and this root is a nondegenerate double
root, then each $\tau_{s_{j}}$ is a transposition by the proposition
above, and therefore 
\begin{equation}
\sgn{\rho_{\partial\Omega}}=(-1)^{r}.\label{eq:boundary-parity-transpositions}
\end{equation}

We note that the permutation $\rho_{\partial\Omega}$ itself is not
uniquely determined by the singular points in $\Omega$: for systems
with several singular points, loops enclosing the same points from
the same base point may produce different permutations \citep{zhong2018winding}.
Nevertheless, the discussion above shows that its sign \emph{is} determined
by them.

\subsection{Flux reversal symmetry}
\begin{prop}[Even number of nondegenerate strong points]
Suppose that $\beta=2$ and that $\mathcal{S}_{\mathrm{s}}\subset\A$
is finite and consists entirely of nondegenerate strong singularities.
Then the number of strong singularities is even: 
\begin{equation}
\#\mathcal{S}_{\mathrm{s}}\in2\Z.\label{eq:even-number-strong-points}
\end{equation}
\end{prop}

\begin{proof}
Reversing all magnetic fluxes leaves the secular polynomial unchanged:
\begin{equation}
p_{-\alpha}(z)=p_{\alpha}(z).\label{eq:flux-reversal-symmetry}
\end{equation}
Hence $\alpha\in\mathcal{S}_{\mathrm{s}}$ if and only if $-\alpha\in\mathcal{S}_{\mathrm{s}}$.
A fixed point of the involution $\alpha\mapsto-\alpha$ has every
component equal to $0$ or $\pi$. At such a fixed point $\alpha_{0}$,
the evenness and $2\pi$-periodicity of $\alpha\mapsto p_{\alpha}(z)$
give 
\begin{equation}
\partial_{\alpha_{1}}p_{\alpha_{0}}(z_{0})=\partial_{\alpha_{2}}p_{\alpha_{0}}(z_{0})=0.\label{eq:fixed-point-flux-derivatives}
\end{equation}
The flux derivatives are therefore not linearly independent over $\R$,
so the singularity is not nondegenerate. The nondegenerate strong
points consequently occur in distinct pairs $\{\alpha,-\alpha\}$. 
\end{proof}

\begin{thm}[One magnetic flux gives no exchange]
Assume that the magnetic space is one-dimensional, $\A=\T$. Then
every loop in flux space has trivial monodromy. 
\end{thm}

\begin{proof}
If $\mathcal{S}\subset\A$ is nonempty, every connected component
of $\T\setminus\mathcal{S}$ is an interval. Every loop in such a
component is contractible and therefore has trivial monodromy. If
$\mathcal{S}$ is empty, Eq.~\eqref{eq:flux-reversal-symmetry} becomes
\begin{equation}
p_{\alpha}(z)=p_{2\pi-\alpha}(z).\label{eq:one-flux-reflection-symmetry}
\end{equation}
The resonance paths traced for $0\leq\alpha\leq\pi$ are retraced
in reverse for $\pi\leq\alpha\leq2\pi$. Since no roots collide, every
root returns to its original label. Thus a full turn has trivial monodromy,
and so does every loop. 
\end{proof}

\section{A two-flux example with three resonances}

\label{sec:three-resonance-example}

\begin{figure}
\includegraphics[scale=0.9]{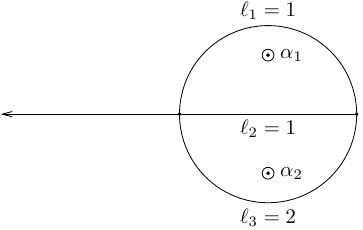}\caption{Mandarin graph with a single lead}
\label{fig: mandarin-graph} 
\end{figure}

We illustrate some of the phenomena discussed above by considering
a mandarin graph. This is the graph consisting of two vertices joined
by three internal edges, with one semi-infinite lead attached to one
of the vertices, standard continuity-Kirchhoff conditions at both vertices, and edge lengths
\begin{equation}
\ell_{1}=\ell_{2}=1,\qquad\ell_{3}=2,\label{eq:theta-edge-lengths}
\end{equation}
see Fig. \ref{fig: mandarin-graph}. Inserting an artificial vertex
of degree two at the midpoint of the edge of length two does not affect
the operator (up to unitary equivalence) and gives an equilateral
core with $\ell=1$, so the framework of Section~\ref{sec:model}
applies. Let $\alpha_{1}$ and $\alpha_{2}$ be the fluxes through
the two independent cycles. The resonance condition can be obtained
by the same procedure as in Subsection~\ref{subsec: z-plane} and
Appendix~\ref{subsec:figure-eight-derivation}. With $z=\rme^{-\rmi k}$,
the resonance condition factors as 
\begin{equation}
(1-z^{2})q_{\alpha}(z)=0,\label{eq:theta-full-secular-factorization}
\end{equation}
where 
\begin{align}
q_{\alpha}(z) & =z^{6}+\left(\frac{2}{3}-a(\alpha)\right)z^{4}-b(\alpha)z^{3}+\left(\frac{1}{2}-a(\alpha)\right)z^{2}+\frac{1}{2},\label{eq:theta-moving-polynomial}\\
a(\alpha) & =\frac{2}{3}\cos\alpha_{1},\qquad b(\alpha)=\frac{2}{3}\bigl(\cos\alpha_{2}+\cos(\alpha_{1}+\alpha_{2})\bigr).\label{eq:theta-coefficients}
\end{align}
The factor $1-z^{2}$ represents the flux-independent eigenvalues
$k\in\pi\Z$ and will be omitted from the discussion. The polynomial
$q_{\alpha}$ has six roots. Since its coefficients are real, its
nonreal roots come in conjugate pairs. At fluxes at which all six
roots are nonreal, they form three conjugate pairs, and we retain
the three roots in $\D_{+}$, which are the three moving resonances.

\begin{figure}[htbp]
\centering \includegraphics[width=0.4\linewidth]{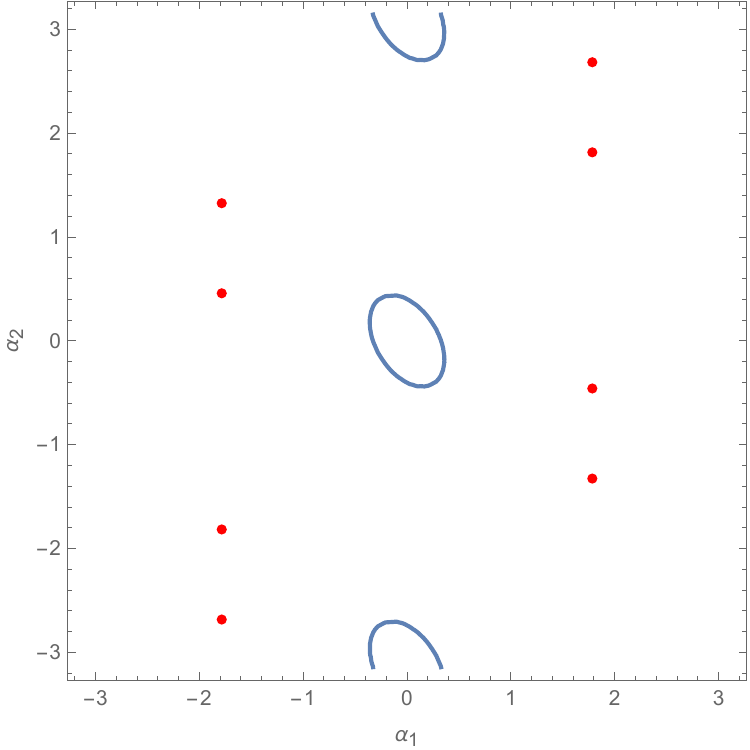}
\caption{The weak (blue) and strong (red) singular sets of the mandarin graph
from Section \ref{sec:three-resonance-example}, for $(\alpha_{1},\alpha_{2})\in(-\pi,\pi]^{2}$.}
\label{fig:double-multiplicities-112} 
\end{figure}

The polynomial $q_{\alpha}$ obeys the flux-reversal symmetry of Eq.~\eqref{eq:flux-reversal-symmetry}:
\begin{equation}
q_{(-\alpha_{1},-\alpha_{2})}(z)=q_{(\alpha_{1},\alpha_{2})}(z).\label{eq:theta-flux-reversal}
\end{equation}
Multiple roots are determined by the condition
\begin{equation}
q_{\alpha}(z)=\partial_{z}q_{\alpha}(z)=0.\label{eq:theta-multiple-root-system}
\end{equation}
Eliminating $z$ from these equations produces the singular set shown
in Fig. \ref{fig:double-multiplicities-112}. The blue curves are
weak singularities, corresponding to real double roots. The red isolated
points are strong singularities, corresponding to nonreal double roots
and their conjugates.

In the displayed fundamental domain, the strong singular points occur
approximately at 
\begin{align}
\alpha_{1} & \approx1.784, & \alpha_{2} & \approx-1.326,-0.458,1.816,2.683,\label{eq:theta-positive-strong-points}\\
\alpha_{1} & \approx-1.784, & \alpha_{2} & \approx1.326,0.458,-1.816,-2.683.\label{eq:theta-negative-strong-points}
\end{align}
The second row is the image of the first under the flux reversal from
Eq. \eqref{eq:theta-flux-reversal}.

\begin{figure}
\centering \begin{subfigure}[t]{.69\textwidth} \centering\captionsetup{width=.9\linewidth}
\includegraphics[width=0.99\linewidth]{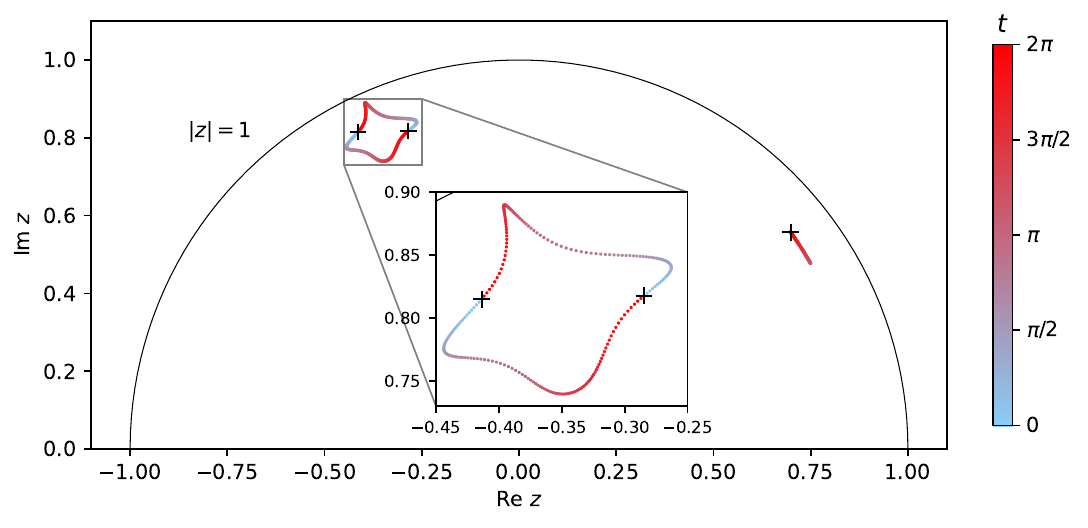}
\caption{Trajectories of three resonances in variable $z=\mathrm{e}^{-\mathrm{i}k}$
in the upper unit half-disk $\protect\D_{+}$ for the loop $\left(\alpha_{1}\left(t\right),\alpha_{2}\left(t\right)\right)=\left(1.784,-0.458\right)+0.15\left(\cos\left(t\right),\sin\left(t\right)\right)$
with  $t\in[0,2\pi)$. The value of the parameter $t$
is marked by the color coding (visible online), ranging from light blue
($t=0$) to red ($t=2\pi$). The initial positions of
the three resonances ($t=0$) are marked by the black crosses.
Two of the resonances exchange their positions, the third one returns
to its original position.}
\label{fig: Mandarin graph trajectory 1a} \end{subfigure}\begin{subfigure}[t]{.31\textwidth}
\centering\captionsetup{width=.9\linewidth} \includegraphics[width=0.99\linewidth]{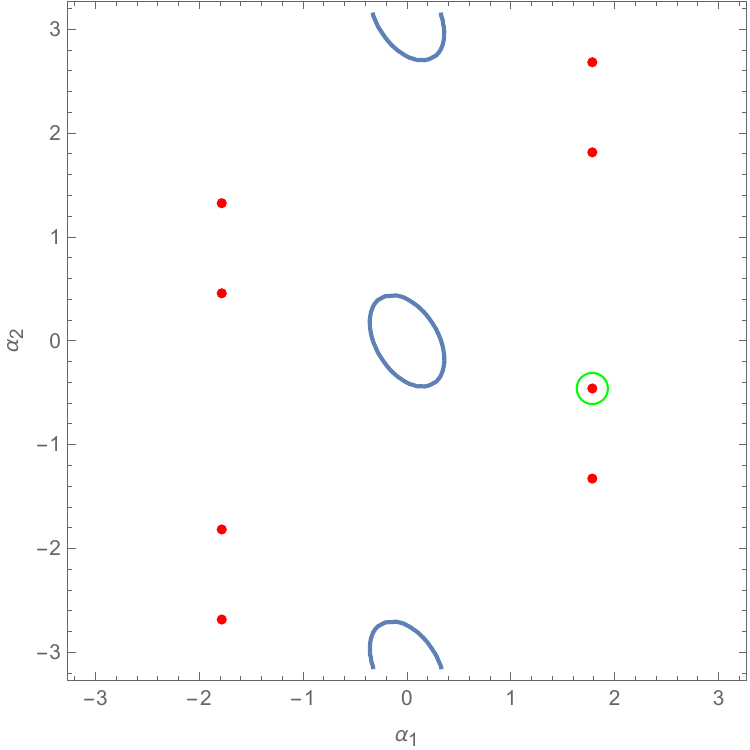}
\caption{The singular sets of Fig. \ref{fig:double-multiplicities-112}, with
the loop marked in green.}
\label{fig: Mandarin graph trajectory 1b} \end{subfigure} \caption{Resonance trajectories for the mandarin graph for a small circle around
a strong singularity.}
\label{fig: Mandarin graph trajectory 1} 
\end{figure}

\begin{figure}
\centering \begin{subfigure}[t]{.69\textwidth} \centering\captionsetup{width=.9\linewidth}
\includegraphics[width=0.99\linewidth]{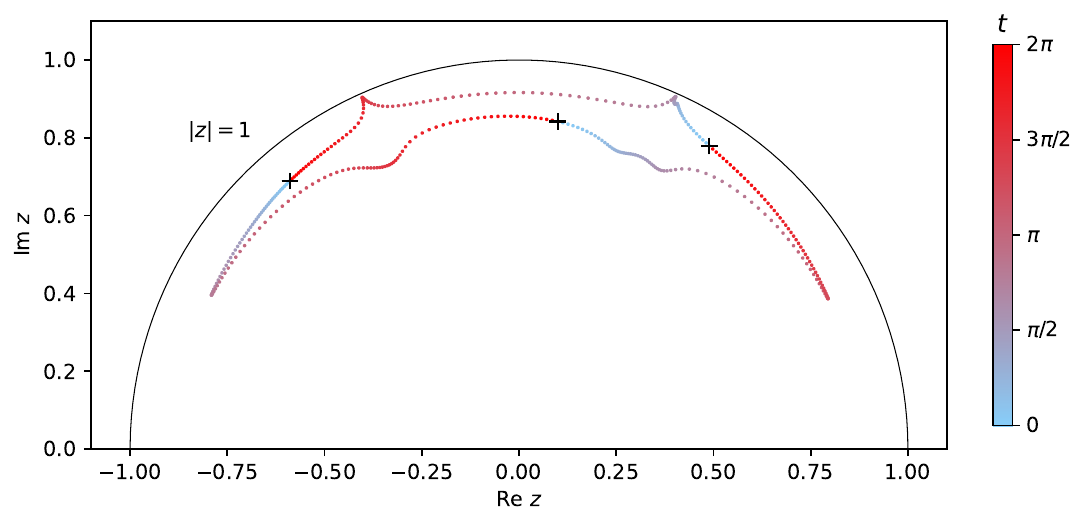}
\caption{Trajectories of three resonances in variable $z=\mathrm{e}^{-\mathrm{i}k}$
in the upper unit half-disk $\mathcal{D}_{+}$ for the loop $\left(\alpha_{1}\left(t\right),\alpha_{2}\left(t\right)\right)=\left(1.784,0.9\right)+\left(0.7\cos\left(t\right),1.6\sin\left(t\right)\right)$
 with $t\in[0,2\pi)$. The value of the parameter $t$
is marked by the color coding (visible online), ranging from light blue
($t=0$) to red ($t=2\pi$). The initial positions of
the three resonances ($t=0$) are marked by the black crosses.
All three resonances exchange their positions cyclically.}
\label{fig: Mandarin graph trajectory 2a} \end{subfigure}\begin{subfigure}[t]{.31\textwidth}
\centering\captionsetup{width=.9\linewidth} \includegraphics[width=0.99\linewidth]{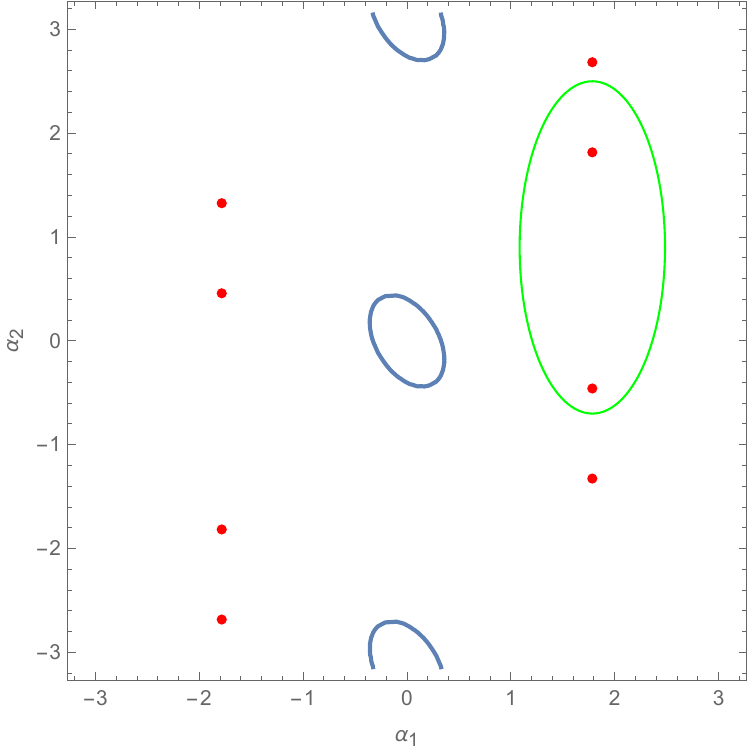}
\caption{The singular sets of Fig. \ref{fig:double-multiplicities-112}, with
the loop marked in green.}
\label{fig: Mandarin graph trajectory 2b} \end{subfigure} \caption{Resonance trajectories for the mandarin graph for an ellipse enclosing
two strong singularities.}
\label{fig: Mandarin graph trajectory 2} 
\end{figure}

\begin{figure}
\centering \begin{subfigure}[t]{.69\textwidth} \centering\captionsetup{width=.9\linewidth}
\includegraphics[width=0.99\linewidth]{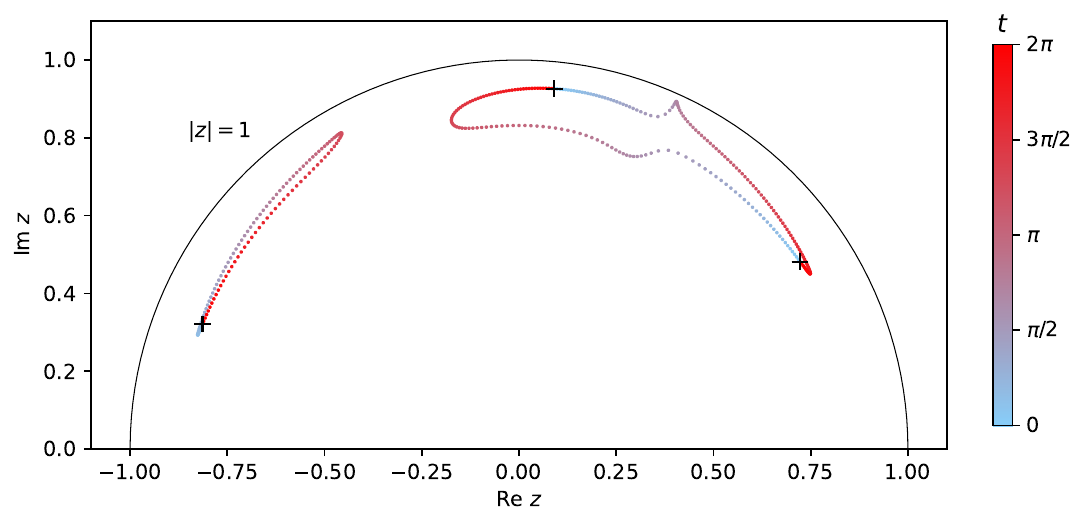}
\caption{Trajectories of three resonances in variable $z=\mathrm{e}^{-\mathrm{i}k}$
in the upper unit half-disk $\mathcal{D}_{+}$ for the loop $\left(\alpha_{1}\left(t\right),\alpha_{2}\left(t\right)\right)=\left(t,1.9\right)$
with $t\in[0,2\pi)$. The value of the parameter $t$
is marked by the color coding (visible online), ranging from light blue
($t=0$) to red ($t=2\pi$). The initial positions of
the three resonances ($t=0$) are marked by the black crosses.
Two of the resonances exchange their positions, the third one returns
to its original position.}
\label{fig: Mandarin graph trajectory 3a} \end{subfigure}\begin{subfigure}[t]{.31\textwidth}
\centering\captionsetup{width=.9\linewidth} \includegraphics[width=0.99\linewidth]{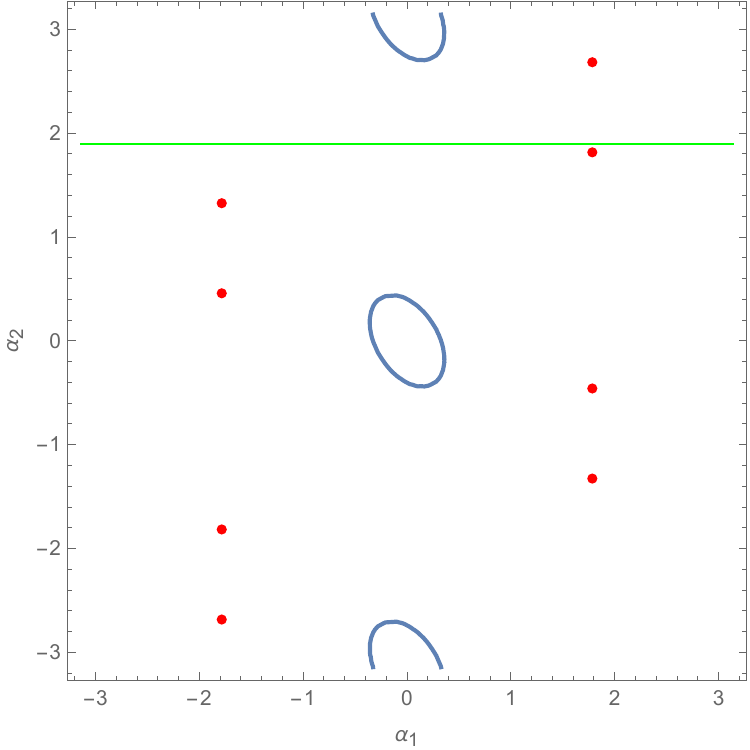}
\caption{The singular sets of Fig. \ref{fig:double-multiplicities-112}, with
the loop marked in green.}
\label{fig: Mandarin graph trajectory 3b} \end{subfigure} \caption{Resonance trajectories for the mandarin graph for a closed loop of
constant $\alpha_{2}$.}
\label{fig: Mandarin graph trajectory 3} 
\end{figure}

Numerically, the monodromy admits a simple branch-cut description.
Let us take the upper cut to be the segment joining the strong singular
points $(\alpha_{1},\alpha_{2})\approx(1.784,1.816)$ and $(1.784,2.683)$,
and the lower cut the segment joining $(1.784,-1.326)$ and $(1.784,-0.458)$.
A loop crossing only the upper cut, an odd number of times, exchanges
two of the resonances, while a loop crossing only the lower cut, an
odd number of times, exchanges a different pair, which shares one
resonance with the first (see Fig.~\ref{fig: Mandarin graph trajectory 1} for a circle trajectory in the flux space surrounding a strong
singularity). A loop crossing each cut exactly once therefore
produces a three-cycle, with the orientation determined by the order
of the two crossings (see Fig.~\ref{fig: Mandarin graph trajectory 2}, where the trajectory is an ellipse crossing both branch cuts). In contrast, a loop surrounding one of the blue
weak-singular ovals induces no permutation of the three selected resonances.
Finally, Fig.~\ref{fig: Mandarin graph trajectory 3}
illustrates that the exchange of resonance positions is possible also
for a straight line in the flux space ($\alpha_{2}$ constant). For
all three figures, the right panel shows the corresponding loop in
the magnetic torus.

\begin{acknowledgments}
We thank Yosi Avron, Gregory Berkolaiko, Pavel Exner, Adam Sawicki,
and Uzy Smilansky for helpful discussions. Some discussions about
this article took place during meetings of the COST Actions CA18232
(MAT-DYN-NET, Mathematical models for interacting dynamics on networks)
and CA24122 (mSPACE, multiscale Stochastics, Patterns, and Analysis
of Combinatorial Environments), which are supported by COST (European
Cooperation in Science and Technology, www.cost.eu). RB was supported
by the Israel Science Foundation (ISF Grant No.~2362/25) and by grant
No.~2024154 from the United States--Israel Binational Science Foundation
(BSF), Jerusalem, Israel. JL was supported by the Czech Science Foundation
within the project 22-18739S and by the Faculty of Science, University
of Hradec Králové within the Excellence project 2213/2019. GS was supported by the Israel Science Foundation (ISF Grant No.~4101/25) and the European Union (ERC, DyAddAlg, Grant Agreement No.~101199203).
We used AI tools for editing the manuscript, checking and revising the proofs,
and writing code for the numerical computations and figures; the authors
take full responsibility for the content. 
\end{acknowledgments}

\appendix

\section{Secular polynomial for the figure-eight graph}

\label{subsec:figure-eight-derivation}We compute the secular polynomial
of the figure-eight graph shown in Figure~\ref{fig: Figure-8-graph}.
The resulting secular polynomial was already written in Eq.~\eqref{eq:figure-eight-polynomial}.
The main purpose of this appendix is to demonstrate how the metric-discrete
correspondence of Proposition~\ref{prop: metric-discrete} can be
used to compute such polynomials quickly.

Consider the metric graph given in Fig.~\ref{fig: Figure-8-graph}
with edge lengths $\ell_{1}=1,\,\ell_{2}=2$. In order to turn the
metric graph into an equilateral graph (i.e., all edge lengths are
equal) we place an artificial vertex of degree two at the middle of
the edge whose length is $\ell_{2}=2$ and label this vertex with
the label $1$. The vertex which joins the two loops with the lead
is labeled $0$. Next, we turn the metric graph to a discrete graph
and label the vertices of the discrete lead by $-1,-2,\ldots$ (so
that the vertex $(\mathfrak{l},n)$ of Section~\ref{subsec:Discrete-graphs}
is labeled $-n$). The degrees of the vertices $-1,0,1$, with the
loop counted twice, are 
\begin{equation}
\deg(-1)=2,\qquad\deg(0)=5,\qquad\deg(1)=2.\label{eq:figure-eight-degrees}
\end{equation}
We choose a gauge in which the loop at $0$ carries the flux $\alpha_{1}$;
of the two edges joining $0$ and $1$, one carries a magnetic phase
$0$ and the other carries a magnetic phase $\alpha_{2}$. The eigenvalue
equation for the normalized Laplacian (\ref{eq:norm-lap}) $L_{\alpha}\psi=\lambda\psi$
at the vertices $-1,0,1$ reads 
\begin{align}
\lambda\psi(-1) & =-\frac{1}{2}\psi(-2)+\psi(-1)-\frac{1}{\sqrt{10}}\psi(0),\label{eq:figure-eight-vertex-minus-one}\\
\lambda\psi(0) & =-\frac{1}{\sqrt{10}}\psi(-1)+\left(1-\frac{2}{5}\cos\alpha_{1}\right)\psi(0)-\frac{1+\rme^{\rmi\alpha_{2}}}{\sqrt{10}}\psi(1),\label{eq:figure-eight-vertex-zero}\\
\lambda\psi(1) & =-\frac{1+\rme^{-\rmi\alpha_{2}}}{\sqrt{10}}\psi(0)+\psi(1).\label{eq:figure-eight-vertex-one}
\end{align}
 With $z=\rme^{-\rmi k}$, we have $\lambda=\lambda(z)$ as in Eq.~\eqref{eq:z-dispersion},
and the outgoing solution on the lead has the form 
\begin{equation}
\psi(n)=Cz^{n},\qquad n=-1,-2,\ldots.\label{eq:figure-eight-outgoing-lead}
\end{equation}
It satisfies the eigenvalue equation at every lead vertex $n\leq-2$
by Eq.~\eqref{eq:z-dispersion}, and it is outgoing, since $\psi(n-1)=\rme^{\rmi k}\psi(n)$.
In particular, $\psi(-1)=Cz^{-1}$ and $\psi(-2)=Cz^{-2}$. Substitution
into Eqs. \eqref{eq:figure-eight-vertex-minus-one}--\eqref{eq:figure-eight-vertex-one}
gives 
\begin{equation}
A(\alpha_{1},\alpha_{2};z)\begin{pmatrix}C\\
\psi(0)\\
\psi(1)
\end{pmatrix}=0,\label{eq:figure-eight-matrix-equation}
\end{equation}
where 
\begin{equation}
A(\alpha_{1},\alpha_{2};z)=\begin{pmatrix}-\frac{1}{2} & \frac{1}{\sqrt{10}} & 0\\[2mm]
\frac{z^{-1}}{\sqrt{10}} & -\frac{1}{2}(z+z^{-1})+\frac{2}{5}\cos\alpha_{1} & \frac{1+\rme^{\rmi\alpha_{2}}}{\sqrt{10}}\\[2mm]
0 & \frac{1+\rme^{-\rmi\alpha_{2}}}{\sqrt{10}} & -\frac{1}{2}(z+z^{-1})
\end{pmatrix}.\label{eq:figure-eight-matrix}
\end{equation}
Direct expansion gives 
\begin{equation}
\det A(\alpha_{1},\alpha_{2};z)=-\frac{1}{8z^{2}}p_{\alpha_{1},\alpha_{2}}(z),\label{eq:figure-eight-determinant}
\end{equation}
with $p_{\alpha_{1},\alpha_{2}}$ given by Eq.~\eqref{eq:figure-eight-polynomial}.
Since $z\neq0$, we get that the resonance condition away from the
Dirichlet values $z=\pm1$ is exactly $p_{\alpha_{1},\alpha_{2}}(z)=0$.\bibliographystyle{plainnat}
\bibliography{Resonance_Choreography_References}

\end{document}